\documentclass[10pt]{article}
\usepackage[margin=1in]{geometry}
\usepackage{amsmath,amssymb,amsthm,booktabs,pgfplots,xcolor}
\usepackage[colorlinks=true,linkcolor=blue,citecolor=blue]{hyperref}
\pgfplotsset{compat=1.18}
\newtheorem{theorem}{Theorem}
\newtheorem{corollary}{Corollary}
\newtheorem{remark}{Remark}
\title{Existence of Three-Cycle for Heterogeneous  Hegselmann--Krause Dynamics}
\author{S.\ Rasoul Etesami and Behrouz Touri\\[4pt]
\small Department of Industrial and Enterprise Systems Engineering\\
\small Coordinated Science Laboratory\\
\small University of Illinois Urbana-Champaign\\
\small\texttt{etesami1,touri1@illinois.edu}}
\date{}
\begin{document}
\maketitle

\begin{abstract}
We present a period-three counterexample for the scalar heterogeneous Hegselmann–Krause opinion dynamics, improving upon our earlier period-ten counterexample \cite{et2026} and closing the gap left by our proof of the nonexistence of period-two orbits. All opinions along the orbit are integers, and the proof can be verified by hand.
\end{abstract}

\section{Introduction}
In the Hegselmann--Krause (HK) model of opinion dynamics
\cite{krause2000,hk2002}, each agent repeatedly updates its opinion to the average of the
opinions that lie within its confidence radius. When all radii are equal, every
trajectory reaches a fixed point in finite time, and bounds on the convergence time are
known \cite{bhcn2013,mohajer2013,eb2015}. For a recent survey of
bounded-confidence models, see \cite{bernardo2024}.

In the heterogeneous model, each agent has its own confidence radius. Mirtabatabaei and
Bullo \cite{mb2012} conjectured that every trajectory of this model converges. Partial
convergence results were established in \cite{mb2012,su2017}, and counterexamples to
two auxiliary conjectures and one theorem in \cite{mb2012} were provided in \cite{how2026}.
The convergence conjecture itself was disproved in \cite{et2026} through the construction of a six-agent
orbit of period ten. In the multidimensional setting, Proskurnikov and Zabarianska
\cite{pz2026} recently showed that five agents suffice to generate
orbits of any prescribed period $m\geq 2$ in dimensions $d\geq 3$
under any non-Euclidean $\ell_q$ norm. Their construction, however,
relies on geometric properties that cannot hold in the scalar setting.
Indeed, for scalar opinions, it was shown in \cite{et2026} that
period-two orbits cannot occur for any number of agents, leaving the
minimum possible period of a nonconstant orbit between three and ten.

This note closes that gap. We construct a ten-agent orbit of period three, thereby
reducing the shortest known period from ten to three and establishing that three is
the minimum possible period of a nonconstant orbit. Our example also shows that the
no-two-cycle theorem in \cite{et2026} is sharp, as the analogous statement for
period three is false. The shorter period, however, comes at the cost of more agents,
ten rather than six.

\section{A cycle of period three}

\noindent
Recall the scalar heterogeneous Hegselmann--Krause (HK) rule with fixed radii
$\rho_i>0$,
\begin{equation}\label{eq:HK}
 x_i(t+1)=\frac1{|N_i(t)|}\sum_{j\in N_i(t)}x_j(t),\qquad
 N_i(t)=\{j:|x_j(t)-x_i(t)|\le\rho_i\}.
\end{equation}
No nonconstant orbit of this model has period two, for any number of agents
\cite{et2026}. We show that period three does occur.

\begin{theorem}\label{thm:three}
Let $W=1117540$. Consider $n=10$ agents with initial opinions
\[
 x(0)=(-W,\,-W,\,-557540,\,-418040,\,-277540,\,277540,\,418040,\,557540,\,W,\,W)
\]
and radii
\[
 \rho=(1,\,1,\,832000,\,976000,\,556000,\,556000,\,976000,\,832000,\,1,\,1).
\]
The heterogeneous HK trajectory \eqref{eq:HK} is periodic with fundamental
period three. The four agents at $\pm W$ never move, and none of the other six
opinions converges.
\end{theorem}

\begin{proof}
We show that the state has the form
\begin{equation}\label{eq:state}
 x(t)=(-W,-W,-w,-v,-u,\,u,v,w,\,W,W),
\end{equation}
where $(u,v,w)=(u(t),v(t),w(t))$ runs periodically through the rows of
Table~\ref{tab:orbit}. The initial state is row $0$. Opinions and radii are
symmetric under $x\mapsto-x$, and \eqref{eq:HK} preserves this symmetry, so
it suffices to follow the agents at $u$, $v$, $w$ and $W$.

\begin{table}[h]
\centering
\begin{tabular}{crrrrrr}
\toprule
 & & & & $u+v$ & $v+w$ & $u+w$\\
$t$ & $u$ & $v$ & $w$ & $(\rho_u=556000)$ & $(\rho_v=976000)$ & $(\rho_w=832000)$\\
\midrule
0 & 277540 & 418040 & 557540 & 695580 & \textbf{975580} & 835080\\
1 & 243895 & 279385 & 697640 & \textbf{523280} & 977025 & 941535\\
2 & 139528 & 418960 & 691200 & 558488 & 1110160 & \textbf{830728}\\
\bottomrule
\end{tabular}
\caption{The orbit and the three state-dependent distances. A distance is
bold when it is at most the radius in its column head.}
\label{tab:orbit}
\end{table}

\emph{Neighborhoods.} In every row $0<u<v<w<W$. The following inclusions
and exclusions hold in all three rows; each bound is the extreme value over
the table.
\begin{itemize}
\item The agent at $u$ ($\rho_u=556000$) sees $-u,u,v,w$, since
 $2u\le555080$ and $w-u\le551672$. It does not see $-w$ or $\pm W$, since
 $u+w\ge830728$ and $W-u\ge840000$.
\item The agent at $v$ ($\rho_v=976000$) sees $-v,-u,u,v,w$ and both agents
 at $W$, since $2v\le837920$, $w-v\le418255$ and $W-v\le838155$. It does not
 see $-W$, since $W+v\ge1396925$.
\item The agent at $w$ ($\rho_w=832000$) sees $u,v,w$ and both agents at $W$,
 since $w-u\le551672$ and $W-w\le560000$. It does not see $-v$, $-w$ or $-W$,
 since $v+w\ge975580$, $2w\ge1115080$ and $W+w>W$.
\item The agents at $W$ see only each other, since $W-w\ge419900>1$. They
 therefore stay at $W$.
\end{itemize}
Three relations remain: whether $u$ sees $-v$, whether $v$ sees $-w$, and
whether $w$ sees $-u$. They are decided by comparing $u+v$, $v+w$ and $u+w$
with $\rho_u$, $\rho_v$ and $\rho_w$. By Table~\ref{tab:orbit}, exactly one of
them holds in each row: $v$ sees $-w$ in row $0$, $u$ sees $-v$ in row $1$,
and $w$ sees $-u$ in row $2$.

\emph{Updates.} Opposite opinions cancel in the averages, so
\begin{equation}\label{eq:reduced}
\begin{aligned}
 u(t+1)&=\begin{cases}\dfrac{w}{5}, & u+v\le\rho_u,\\[6pt]
                      \dfrac{v+w}{4}, & \text{otherwise,}\end{cases}
 \qquad
 v(t+1)=\begin{cases}\dfrac{2W}{8}, & v+w\le\rho_v,\\[6pt]
                      \dfrac{w+2W}{7}, & \text{otherwise,}\end{cases}\\[6pt]
 w(t+1)&=\begin{cases}\dfrac{v+w+2W}{6}, & u+w\le\rho_w,\\[6pt]
                      \dfrac{u+v+w+2W}{5}, & \text{otherwise.}\end{cases}
\end{aligned}
\end{equation}
With $2W=2235080$, the three steps are as follows.
\begin{align*}
 \text{Row }0\to1:&&
 \tfrac{418040+557540}{4}&=243895, &
 \tfrac{2235080}{8}&=279385, &
 \tfrac{277540+418040+557540+2235080}{5}&=697640;\\
 \text{Row }1\to2:&&
 \tfrac{697640}{5}&=139528, &
 \tfrac{697640+2235080}{7}&=418960, &
 \tfrac{243895+279385+697640+2235080}{5}&=691200;\\
 \text{Row }2\to0:&&
 \tfrac{418960+691200}{4}&=277540, &
 \tfrac{691200+2235080}{7}&=418040, &
 \tfrac{418960+691200+2235080}{6}&=557540.
\end{align*}
Hence $x(3)=x(0)$, and by induction the orbit repeats forever. Each of $u$, $v$
and $w$ takes three distinct values in Table~\ref{tab:orbit}. The fundamental
period is therefore three, and none of the six moving opinions converges.
\end{proof}

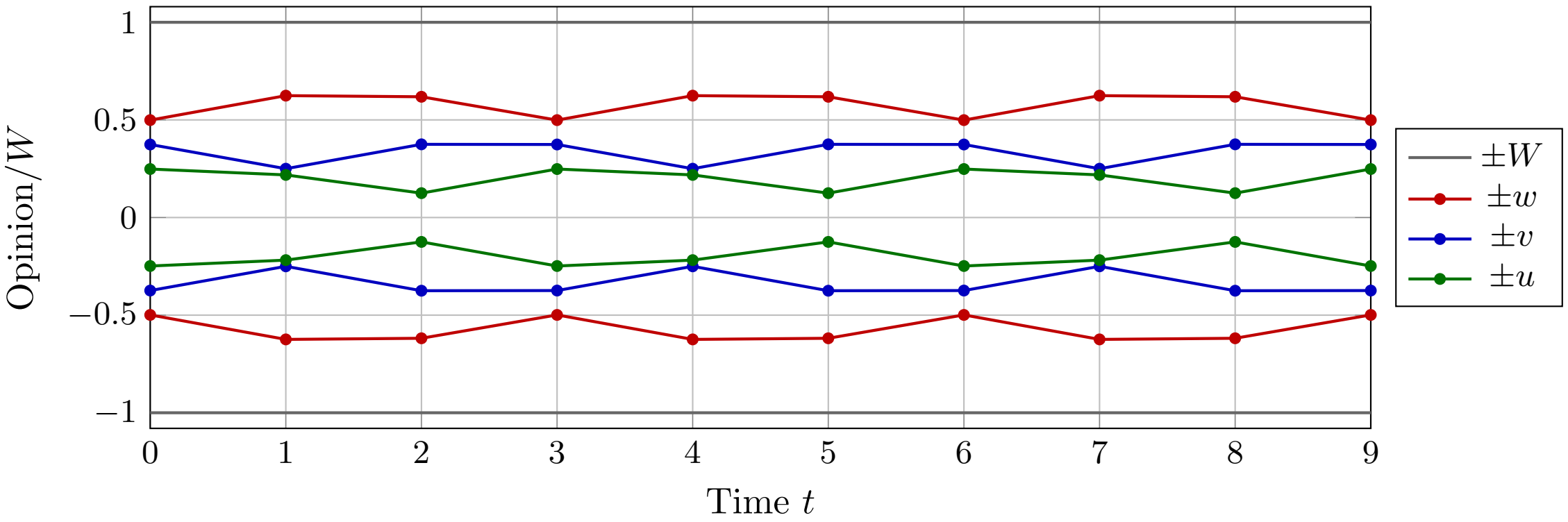
\begin{figure}[h]
\centering
\begin{tikzpicture}
\begin{axis}[width=0.8\textwidth,height=5.6cm,xlabel={Time $t$},ylabel={Opinion$/W$},
 xmin=0,xmax=9,ymin=-1.08,ymax=1.08,xtick={0,...,9},grid=major,
 legend style={at={(1.02,0.5)},anchor=west,font=\small},tick label style={font=\small}]
\addplot[black!60,thick] coordinates {(0,1) (9,1)};\addlegendentry{$\pm W$}
\addplot[red!75!black,thick,mark=*,mark size=1.2pt] coordinates {(0,.49890) (1,.62426) (2,.61850) (3,.49890) (4,.62426) (5,.61850) (6,.49890) (7,.62426) (8,.61850) (9,.49890)};\addlegendentry{$\pm w$}
\addplot[blue!75!black,thick,mark=*,mark size=1.2pt] coordinates {(0,.37407) (1,.25) (2,.37490) (3,.37407) (4,.25) (5,.37490) (6,.37407) (7,.25) (8,.37490) (9,.37407)};\addlegendentry{$\pm v$}
\addplot[green!45!black,thick,mark=*,mark size=1.2pt] coordinates {(0,.24835) (1,.21824) (2,.12485) (3,.24835) (4,.21824) (5,.12485) (6,.24835) (7,.21824) (8,.12485) (9,.24835)};\addlegendentry{$\pm u$}
\addplot[black!60,thick] coordinates {(0,-1) (9,-1)};
\addplot[red!75!black,thick,mark=*,mark size=1.2pt] coordinates {(0,-.49890) (1,-.62426) (2,-.61850) (3,-.49890) (4,-.62426) (5,-.61850) (6,-.49890) (7,-.62426) (8,-.61850) (9,-.49890)};
\addplot[blue!75!black,thick,mark=*,mark size=1.2pt] coordinates {(0,-.37407) (1,-.25) (2,-.37490) (3,-.37407) (4,-.25) (5,-.37490) (6,-.37407) (7,-.25) (8,-.37490) (9,-.37407)};
\addplot[green!45!black,thick,mark=*,mark size=1.2pt] coordinates {(0,-.24835) (1,-.21824) (2,-.12485) (3,-.24835) (4,-.21824) (5,-.12485) (6,-.24835) (7,-.21824) (8,-.12485) (9,-.24835)};
\end{axis}
\end{tikzpicture}
\caption{Three periods of the orbit in Theorem~\ref{thm:three}, scaled by $W$.}
\end{figure}

Since period two is impossible for every $n$ \cite{et2026}, Theorem~\ref{thm:three} gives the
following.

\begin{corollary}\label{cor:min}
The smallest fundamental period of a nonconstant periodic orbit of the scalar
heterogeneous HK model, over all numbers of agents and all positive radii, is
three.
\end{corollary}

In particular, the no-two-cycle theorem of \cite{et2026} is sharp. It excludes
period two for every number of agents and all radii, and no such theorem can
hold for period three.

\begin{remark}[Nonconvergence on an open set of opinions]\label{rem:open}
Every neighborhood comparison involving a moving agent is strict, with slack
at least $976000-975580=420$. Perturb the six moving initial opinions by at most
$\varepsilon<210$, not necessarily symmetrically. A step of \eqref{eq:HK} with
unchanged neighborhoods averages the errors, so they remain at most
$\varepsilon$. Pairwise distances then change by at most $2\varepsilon<420$, so
the neighborhoods are indeed unchanged. By induction, the perturbed trajectory
stays within $\varepsilon$ of the orbit forever and does not converge.
\end{remark}

\begin{remark}[Distinct opinions and other population sizes]
The agents at $W$ may be placed at $W-1$ and $W+1$ instead, still with radius
$1$, and similarly at $-W$. They remain stationary, and since each pair's sum
and the neighborhoods of the moving agents are unchanged, the same three-cycle
is obtained with all ten opinions distinct. Adding agents too far away to
interact gives a three-cycle for every $n\ge10$. We do not claim that ten is
the minimum number of agents for period three.
\end{remark}

\section*{Acknowledgment}
The example in Theorem~\ref{thm:three} was found using Claude (Claude Opus 5.6,
Anthropic).

\bibliographystyle{unsrt}
\bibliography{three-cycle}

\end{document}